\documentclass[12pt, reqno, a4paper]{amsart}
\usepackage[all]{xy}
\usepackage{xcolor}
\usepackage{ amssymb, amsmath, enumerate, amsfonts, amsthm, mathrsfs, url, bm, mathtools, comment}

\numberwithin{equation}{section}

\usepackage{xcolor}  	
\usepackage{hyperref}
\hypersetup{
	colorlinks,
    linkcolor={blue!60!black},
    citecolor={blue!60!black},
    urlcolor={red!60!black}
}

\usepackage{color}

\usepackage[margin=1.25in]{geometry}

\RequirePackage{doi}

\usepackage[square,sort,comma,numbers]{natbib}
\makeatletter
\@namedef{subjclassname@2020}{%
  \textup{2020} Mathematics Subject Classification}
\makeatother

\newtheorem{theorem}{Theorem}[section]

\newtheorem{corollary}[theorem]{Corollary}

\newtheorem{proposition}[theorem]{Proposition}
\newtheorem{lemma}[theorem]{Lemma}
\newtheorem{example}[theorem]{Example}

\theoremstyle{definition}

\newtheorem*{remark}{Remark}

\numberwithin{theorem}{section}

\author{Manuel Saavedra}
\address{Departamento de Matematica, Universidade Estadual Paulista, Sao José
do Rio Preto, SP, Brasil}
\email{manuel.saavmath@gmail.com}

\author{Helmuth Villavicencio}
\address{Instituto de Matemática y Ciencias Afines, Universidad Nacional de Ingeniería, Av. Túpac Amaru 210, Lima, Peru}
\email{hvillavicencio@imca.edu.pe}

\thanks{Manuel Saavedra was supported by Fapesp Grant 2026/08439-1. Helmuth Villavicencio was partially supported by CONCYTEC through the PROCIENCIA Program, under the MathAmSud 2024 call [Contract No. PE501092626-2024].
}

\begin{document}


\title{Bounded and periodic shadowing in linear dynamics}

\dedicatory{Dedicated to the Universidad Nacional de Ingeniería (Lima, Peru) on the occasion of its 150th anniversary.}

\begin{abstract}
We prove that bounded shadowing, periodic shadowing and strict
periodic shadowing are equivalent for invertible operators on
complex Banach spaces. We also establish a common spectral
characterization of these properties. More precisely, an invertible
operator \(T\) has bounded shadowing if and only if \(\lambda I-T\)
is semi-regular for every \(\lambda\) on the unit circle.
We further show that every invertible hypercyclic operator with
bounded shadowing satisfies the Frequent Hypercyclicity Criterion
and characterize periodic shadowing for invertible bilateral
weighted shifts on Banach sequence spaces. Finally, we prove that
the interior of the class of invertible operators with bounded
shadowing consists precisely of those having the shadowing
property or uniform expansivity.
\end{abstract}

\maketitle

\section{Introduction}
\label{sec:introduction}

For an invertible operator \(T\) on a complex Banach space \(X\),
shadowing and uniform expansivity admit parallel spectral
characterizations in terms of the operators \(\lambda I-T\),
where \(\lambda\) ranges over the unit circle \(\mathbb T\).
Indeed, \(T\) has the shadowing property if and only if
\(\lambda I-T\) is surjective for every \(\lambda\in\mathbb T\).
This characterization was obtained by
Pituk~\cite[Theorem~1.7]{PitukH} in the Hilbert space setting
and by Dragi\v{c}evi\'c and Pituk~\cite[Theorem~2.2]{DP}
for general Banach spaces
(see also \cite[Proposition~4.6]{MNST}).
Replacing surjectivity by boundedness below yields Hedlund's
characterization of uniform expansivity~\cite[Theorem~1]{Hedlund}.
Recall that \(T\) is \emph{uniformly expansive} if there exists
\(m\geq1\) such that
\(\max\{\|T^mx\|,\|T^{-m}x\|\}\geq 2\|x\|\) for every \(x\in X\).

Recent developments have also shed light on the relations
between shadowing, stability and generalized hyperbolicity.
Under the assumption that \(\ker(\lambda I-T)\) is complemented
in \(X\) for every \(\lambda\in\mathbb T\), the shadowing
property, topological stability and strong Lipschitz structural
stability are equivalent~\cite[Theorem~3.5]{MNST}.
For an operator with the shadowing property, this
complementability assumption amounts to the existence of a
bounded linear right inverse of \(\lambda I-T\) for every
\(\lambda\in\mathbb T\).
The dependence of these right inverses on the spectral parameter
plays a central role in Pituk's characterization of generalized
hyperbolicity~\cite[Theorem~C]{PitukGH}. More precisely, \(T\)
is generalized hyperbolic if and only if, on some open annulus
containing \(\mathbb T\), the operators \(\lambda I-T\) admit
a continuous family of right inverses satisfying the resolvent
identity.

In this paper, we investigate how the spectral characterization
of shadowing changes when one restricts the class of pseudo-orbits
under consideration.

Recall that, for \(\delta>0\), a sequence
\((x_n)_{n\in\mathbb Z}\) in \(X\) is a
\emph{\(\delta\)-pseudo-orbit} of \(T\) if
\[
    \|x_{n+1}-Tx_n\|\leq\delta
    \qquad \forall\,n\in\mathbb Z.
\]
Given \(\varepsilon>0\), we say that \(y\in X\)
\emph{\(\varepsilon\)-shadows} the sequence \((x_n)_{n\in\mathbb Z}\)
if \(\|x_n-T^ny\|<\varepsilon\) for every \(n\in\mathbb Z\).
The operator \(T\) is said to have the \emph{shadowing property}
if, for every \(\varepsilon>0\), there exists \(\delta>0\) such
that every \(\delta\)-pseudo-orbit of \(T\) is
\(\varepsilon\)-shadowed by some \(y\in X\).

A natural way to obtain variants of the shadowing property
is to restrict the time interval on which pseudo-orbits are
defined. Considering the nonnegative integers or arbitrary
finite intervals gives rise to \emph{positive shadowing} and
\emph{finite shadowing}, respectively. Bernardes and
Peris~\cite[Theorem~1]{bernardes2024shadowing} showed that,
for invertible operators on Banach spaces, both properties
are equivalent to the shadowing property.

The two restrictions of interest here concern
the pseudo-orbits themselves. In the definition of the
\emph{bounded shadowing property}, we require that every bounded
\(\delta\)-pseudo-orbit be \(\varepsilon\)-shadowed by some
\(y\in X\). For the \emph{periodic shadowing property}, we
require that every periodic \(\delta\)-pseudo-orbit be
\(\varepsilon\)-shadowed by a periodic point \(y\in X\).
The periods of the pseudo-orbit and the shadowing point need
not coincide. If, in addition, for every \(p\)-periodic
pseudo-orbit the shadowing point \(y\) can be chosen so that
\(T^py=y\), we speak of the \emph{strict periodic shadowing
property}. In both periodic versions, the choice of \(\delta\)
must be independent of \(p\). The one-sided counterpart of
periodic shadowing is referred to as \emph{positive periodic
shadowing}.

Bernardes and Peris~\cite[Theorem~18]{bernardes2024shadowing}
proved that every generalized hyperbolic operator on a Banach
space, whether invertible or not, has the positive periodic
shadowing property. Moreover, for a unilateral weighted backward
shift \(B_\omega\) with a bounded sequence of nonzero weights
on \(\ell^p(\mathbb N)\), \(1\leq p<\infty\), or
\(c_0(\mathbb N)\), they established the equivalence of positive
shadowing, positive periodic shadowing and generalized
hyperbolicity~\cite[Theorem~21]{bernardes2024shadowing}.
The situation is quite different for bilateral weighted shifts.
Indeed, as shown in
\cite[Corollary~23]{bernardes2024shadowing}, even within the
class of invertible bilateral weighted shifts, periodic
shadowing does not imply the shadowing property.

The study of bounded shadowing is closely related to the structure
of the subspace
\[
    E^c(T)=\bigl\{x\in X:\sup_{n\in\mathbb Z}\|T^nx\|<\infty\bigr\}.
\]
Indeed, any point shadowing a bounded pseudo-orbit necessarily
belongs to \(E^c(T)\). Lee and Morales~\cite{LM} introduced the
bounded shadowing property in the course of proving that an
invertible operator with the shadowing property is hyperbolic
if and only if \(E^c(T)\) is closed. Under the same hypothesis,
Arbieto~\cite[Theorem~3.5(a)]{Arbieto} showed that every point
of \(E^c(T)\) can be approximated in the norm of \(X\) by points
whose orbits decay exponentially in both time directions.

Dragi\v{c}evi\'c~\cite[Theorem~4.1]{Dragi}
established a characterization of bounded shadowing in terms
of the closed invariant subspace \(M=\overline{E^c(T)}\).
Namely, an invertible operator \(T\) has bounded shadowing
if and only if its restriction to \(M\) has the shadowing
property and the operator induced by \(T\) on \(X/M\) is
uniformly expansive. Thus, the two spectral conditions discussed
at the beginning of this introduction arise naturally in the
study of bounded shadowing, one on the invariant subspace \(M\)
and the other on the quotient space \(X/M\).

In view of this characterization, it is natural to ask whether
bounded shadowing can be described directly in terms of the
spectral properties of \(T\), without first determining the
subspace \(M\). A related question concerns the interplay
between bounded shadowing and periodic shadowing. Although
every periodic pseudo-orbit is bounded, the definition of
bounded shadowing gives no indication as to whether the
shadowing point can be chosen to be periodic. In the other
direction, it is unclear to what extent the shadowing of
periodic pseudo-orbits determines the shadowing of arbitrary
bounded pseudo-orbits.

Throughout the paper, \(X\) denotes a complex Banach space
and \(T\in\mathcal L(X)\) is assumed to be invertible.

The preceding considerations lead us to the following questions.
\begin{enumerate}
    \item[\textup{1.}] Does bounded shadowing admit a spectral
    characterization directly in terms of the operators
    \(\lambda I-T\) on \(X\), with \(\lambda\in\mathbb T\)?

    \item[\textup{2.}] Does periodic shadowing admit such a
    spectral characterization?

    \item[\textup{3.}] Are bounded shadowing and periodic
    shadowing equivalent?
\end{enumerate}

Our main result answers all three questions in the affirmative.
The spectral notion underlying these equivalences is that of
semi-regularity. Recall that a bounded linear operator \(S\)
is \emph{semi-regular} if its range is closed and
\[
    \ker S\subseteq\bigcap_{j\geq1}\operatorname{ran}S^j .
\]
For equivalent formulations, see Mbekhta and
Ouahab~\cite[Lemma~2.1 and Definition~2.2]{MO}.
\begin{theorem}\label{thm:bounded-periodic-shadowing}
Let \(X\) be a complex Banach space and let \(T\in\mathcal L(X)\)
be invertible. The following assertions are equivalent.
\begin{enumerate}
    \item[\textup{(i)}] \(T\) has bounded shadowing.

    \item[\textup{(ii)}] \(T\) has periodic shadowing.

    \item[\textup{(iii)}] \(T\) has strict periodic shadowing.

    \item[\textup{(iv)}] The operator \(\lambda I-T\) is
    semi-regular for every \(\lambda\in\mathbb T\).
\end{enumerate}
\end{theorem}

Observe that both surjectivity and boundedness below imply
semi-regularity. Theorem~\ref{thm:bounded-periodic-shadowing}
therefore provides a common spectral framework for the two
conditions appearing in Dragi\v{c}evi\'c's characterization.
It also shows that requiring the shadowing point to be fixed
by \(T^p\) for each \(p\)-periodic pseudo-orbit imposes no
additional restriction.

We briefly describe one of the main ideas behind the proof.
Given a root of unity \(\zeta\) and \(x\in X\), consider the
periodic sequence \((\zeta^n x)_{n\in\mathbb Z}\). Its error
at time \(n\) is precisely \(\zeta^n(\zeta I-T)x\). Assuming
that \(T\) has periodic shadowing, a rescaling argument yields
a periodic point \(y\in X\) such that
\[
    \|\zeta^n x-T^ny\|\leq C\|(\zeta I-T)x\|
    \qquad \forall\,n\in\mathbb Z.
\]
Averaging \(\zeta^{-n}T^ny\) over a common period of the two
sequences gives a vector in \(\ker(\zeta I-T)\), whence
\[
    \operatorname{dist}\bigl(x,\ker(\zeta I-T)\bigr)
    \leq C\|(\zeta I-T)x\|.
\]
The essential point is that the constant \(C\) is independent
of the order of \(\zeta\). In Section~\ref{sec:proof}, we exploit
this uniformity to establish semi-regularity on the entire unit
circle.

The proof also singles out the closed linear span of the
unimodular eigenvectors of \(T\). In Section~\ref{sec:bounded-orbits}
we identify this subspace with \(M=\overline{E^c(T)}\) under
bounded shadowing. This yields an alternative proof of
Dragi\v{c}evi\'c's characterization and shows that
\[
    M=\overline{\operatorname{Per}(T)}=\operatorname{CR}(T),
\]
where \(\operatorname{Per}(T)\) and \(\operatorname{CR}(T)\)
denote the set of periodic points and the chain recurrent set
of \(T\), respectively.

In Section~\ref{sec:decay} we consider bounded sequences that
satisfy the orbit equation except at finitely many indices.
Under bounded shadowing, one can preserve all these errors
and change the zeroth term by arbitrarily little while obtaining
exponential decay in both time directions.
For bounded orbits, this yields the Frequent Hypercyclicity
Criterion for \(T|_M\) whenever \(M\) is nonzero and separable.
In particular, every hypercyclic operator with bounded shadowing
satisfies this criterion.

In Section~\ref{sec:orbital} we endow \(E^c(T)\) with the
orbital norm \(\|x\|_T=\sup_{n\in\mathbb Z}\|T^nx\|\).
Suppose that \(T\) has bounded shadowing and \(E^c(T)\ne\{0\}\).
Using the exponential decay established in Section~\ref{sec:decay},
we show that \(E^c(T)\) contains a complemented invariant
subspace on which \(T\) is similar to the bilateral shift on
\(\ell^\infty(\mathbb Z)\). This subspace can be chosen to
contain the orbit of any prescribed periodic point.

In Section~\ref{sec:shifts} we address a problem of Bernardes and
Peris~\cite[Problem~C]{bernardes2024shadowing} by characterizing
periodic shadowing for invertible bilateral weighted shifts on
Banach sequence spaces. On \(c_0(\mathbb Z)\) and
\(\ell^p(\mathbb Z)\), \(1\leq p<\infty\), such a shift \(B_w\)
has periodic shadowing if and only if \(I-B_w\) has closed range.
For a fixed sequence of weights whose moduli are bounded above
and bounded away from zero, periodic shadowing is independent
of the choice of space among those listed above. This answers
a question of Hevessy and Raunig~\cite[Question~4.13]{HR}
for invertible shifts.

Finally, in Section~\ref{sec:perturbations} we determine which
automorphisms retain bounded shadowing under all sufficiently
small perturbations in the operator norm. The two properties
with which we began reappear here. The interior of the class
of automorphisms with bounded shadowing consists precisely of
those with the shadowing property or uniform expansivity.

\section{A spectral characterization of bounded and periodic shadowing}
\label{sec:proof}

The main purpose of this section is to prove
Theorem~\ref{thm:bounded-periodic-shadowing}.

Write \(\mathcal X=\ell^\infty(\mathbb Z,X)\) and, for each
\(p\geq1\), let \(\mathcal X_p\) denote the closed subspace of
\(\mathcal X\) consisting of all \(p\)-periodic sequences.
Consider the well-known difference operator
\(D_T\colon\mathcal X\to\mathcal X\) defined by
\[
    D_Tz=(x_{n+1}-Tx_n)_{n\in\mathbb Z},
    \qquad z=(x_n)_{n\in\mathbb Z}\in\mathcal X.
\]
Thus, \(z\) is a bounded \(\delta\)-pseudo-orbit of \(T\) if and
only if \(\|D_Tz\|_\infty\leq\delta\). Moreover, since \(T\) is
invertible, \(z\in\ker D_T\) if and only if \(x_n=T^nx_0\) for
every \(n\in\mathbb Z\).

The distance from \(z\) to \(\ker D_T\) measures how closely
\(z\) can be approximated, uniformly in time, by an orbit of
\(T\). To compare this distance with the size of the errors,
let \(C_b(T)\) denote the infimum of all constants \(C>0\)
such that, for every \(z=(x_n)_{n\in\mathbb Z}\in\mathcal X\),
there exists \(y\in X\) satisfying
\begin{equation}\label{eq:trace}
    \sup_{n\in\mathbb Z}\|x_n-T^ny\|
    \leq C\|D_Tz\|_\infty .
\end{equation}
For each \(p\geq1\), we define \(C_p(T)\) analogously, restricting
\(z\) to \(\mathcal X_p\) and requiring that \(T^py=y\).
In both cases, we adopt the convention
\(\inf\varnothing=+\infty\).

\begin{lemma}\label{lem:closed}
The following assertions are equivalent.
\begin{enumerate}
    \item[\textup{(i)}] \(T\) has bounded shadowing.

    \item[\textup{(ii)}] There exists \(C>0\) such that
    \[
        \operatorname{dist}_\infty(z,\ker D_T)
        \leq C\|D_Tz\|_\infty
        \qquad (z\in\mathcal X).
    \]

    \item[\textup{(iii)}] The range of \(D_T\) is closed in
    \(\mathcal X\).
\end{enumerate}
The infimum of the constants \(C\) in \textup{(ii)} is \(C_b(T)\).
Moreover, \(T\) has strict periodic shadowing if and only if
\(\sup_{p\geq1}C_p(T)<\infty\).
\end{lemma}

\begin{proof}
Suppose that \textup{(i)} holds and choose \(\delta>0\) corresponding
to \(\varepsilon=1\). Fix \(z=(x_n)_{n\in\mathbb Z}\in
\mathcal X\setminus\ker D_T\) and put
\(\alpha=\delta/\|D_Tz\|_\infty\).
Observe that \(\alpha z=(\alpha x_n)_{n\in\mathbb Z}\) is a bounded
\(\delta\)-pseudo-orbit of \(T\), since
\[
    \|D_T(\alpha z)\|_\infty
    =\alpha\|D_Tz\|_\infty=\delta .
\]
Moreover, multiplication by \(\alpha\) maps \(\ker D_T\) onto
itself, so that
\[
    \operatorname{dist}_\infty(\alpha z,\ker D_T)
    =\inf_{w\in\ker D_T}\|\alpha z-\alpha w\|_\infty
    =\alpha\operatorname{dist}_\infty(z,\ker D_T).
\]
By the bounded shadowing property, there exists \(y\in X\) such that
\[
    \|\alpha x_n-T^ny\|<1
    \qquad\forall\, n\in\mathbb Z.
\]
Since \(\alpha z\) is bounded, so is \((T^ny)_{n\in\mathbb Z}\).
Consequently, \((T^ny)_{n\in\mathbb Z}\in\ker D_T\).
Combining this estimate with the preceding identity, we obtain
\[
   \operatorname{dist}_\infty(z,\ker D_T)
    =\frac{1}{\alpha}
      \operatorname{dist}_\infty(\alpha z,\ker D_T)
    \leq\frac{1}{\alpha}
      \sup_{n\in\mathbb Z}\|\alpha x_n-T^ny\|
    \leq\frac{1}{\alpha}
    =\frac{1}{\delta}\|D_Tz\|_\infty.
\]
Since the resulting inequality holds trivially for
\(z\in\ker D_T\), we conclude that \textup{(ii)} holds with
\(C=1/\delta\).

Now, assume that \textup{(ii)} holds and fix
\(\varepsilon>0\). Choose \(\delta>0\) so that \(C\delta<\varepsilon\).
Then every bounded \(\delta\)-pseudo-orbit
\(z=(x_n)_{n\in\mathbb Z}\) of \(T\) satisfies
\[
    \operatorname{dist}_\infty(z,\ker D_T)
    \leq C\|D_Tz\|_\infty
    \leq C\delta<\varepsilon .
\]
It follows that there exists \(y\in X\) such that
\[
    \|x_n-T^ny\|<\varepsilon
    \qquad\forall\, n\in\mathbb Z,
\]
which proves \textup{(i)}.
We now establish the equivalence between \textup{(ii)} and
\textup{(iii)}. To this end, consider the bounded linear bijection
\[
    \widetilde D_T\colon
    \mathcal X/\ker D_T\longrightarrow\operatorname{ran}D_T,
    \qquad
    \widetilde D_T(z+\ker D_T)=D_Tz,
\]
where \(\operatorname{ran}D_T\) is endowed with the norm inherited
from \(\mathcal X\). Observe that, for every \(z\in\mathcal X\),
\[
    \|\widetilde D_T^{-1}(D_Tz)\|_{\mathcal X/\ker D_T}
    =\|z+\ker D_T\|_{\mathcal X/\ker D_T}
    =\operatorname{dist}_\infty(z,\ker D_T).
\]
Consequently, condition \textup{(ii)} is equivalent to the
boundedness of \(\widetilde D_T^{-1}\).

On the other hand, since \(\ker D_T\) is a closed subspace of
\(\mathcal X\), the quotient \(\mathcal X/\ker D_T\) is a Banach
space. Thus, if \textup{(iii)} holds, the boundedness of
\(\widetilde D_T^{-1}\) follows from the bounded inverse theorem.
In turn, if \(\widetilde D_T^{-1}\) is bounded, then
\(\operatorname{ran}D_T\) is isomorphic to
\(\mathcal X/\ker D_T\) and is therefore complete. Hence
\(\operatorname{ran}D_T\) is closed in \(\mathcal X\), which
establishes the desired equivalence.

Let us now identify the optimal constant in \textup{(ii)}.
It follows directly from the definition of distance that every
constant admissible in the definition of \(C_b(T)\) satisfies
the inequality in \textup{(ii)}. Now, suppose that this inequality
holds for some \(C>0\) and fix \(C'>C\). For every
\(z=(x_n)_{n\in\mathbb Z}\in\mathcal X\setminus\ker D_T\), we have
\[
    \operatorname{dist}_\infty(z,\ker D_T)
    \leq C\|D_Tz\|_\infty
    < C'\|D_Tz\|_\infty .
\]
It follows from the last inequality that there exists \(y\in X\)
such that
\[
    \sup_{n\in\mathbb Z}\|x_n-T^ny\|
    < C'\|D_Tz\|_\infty .
\]
If \(z\in\ker D_T\), it suffices to take \(y=x_0\) to obtain
the corresponding non-strict inequality. Therefore, every
\(C'>C\) is admissible in the definition of \(C_b(T)\).
Since \(C'>C\) was arbitrary, we conclude that \(C_b(T)\)
coincides with the infimum of the constants in \textup{(ii)}.
In particular, whenever \(\operatorname{ran}D_T\) is closed,
the preceding description of \(\widetilde D_T^{-1}\) yields
\[
    C_b(T)=\|\widetilde D_T^{-1}\|.
\]

Finally, observe that multiplication by a nonzero scalar
preserves periodicity. Hence, if \(T\) has strict periodic
shadowing, the same argument used in the proof of
\(\textup{(i)}\Rightarrow\textup{(ii)}\), applied to
\(\mathcal X_p\), yields
\[
    C_p(T)\leq\frac{1}{\delta}
    \qquad\forall\,p\geq1,
\]
where \(\delta>0\) corresponds to \(\varepsilon=1\) in the
definition of strict periodic shadowing and is independent of \(p\).

Now, suppose that \(\sup_{p\geq1}C_p(T)<\infty\) and fix
\(C>\sup_{p\geq1}C_p(T)\). Given \(\varepsilon>0\), choose
\(\delta>0\) so that \(C\delta<\varepsilon\).
For every \(p\geq1\) and every \(p\)-periodic
\(\delta\)-pseudo-orbit \(z=(x_n)_{n\in\mathbb Z}\) of \(T\),
the definition of \(C_p(T)\) ensures the existence of
\(y\in X\) with \(T^py=y\) such that
\[
    \sup_{n\in\mathbb Z}\|x_n-T^ny\|
    \leq C\|D_Tz\|_\infty
    \leq C\delta<\varepsilon .
\]
Since the choice of \(\delta\) is independent of \(p\), it follows
that \(T\) has strict periodic shadowing.
\end{proof}

We now turn to the second closed range condition. If \(\zeta\)
is a root of unity, the sequence \((\zeta^n x)_{n\in\mathbb Z}\)
is periodic and its error at time \(n\) is
\(\zeta^n(\zeta I-T)x\). Thus the size of the error is independent
of \(n\). In the proof of Theorem~\ref{thm:bounded-periodic-shadowing},
we shall use this identity to estimate the distance from \(x\)
to \(\ker(\zeta I-T)\).

To pass from the roots of unity to the whole circle, we need to
understand how the kernels vary with the parameter. Write
\(S_\lambda=\lambda I-T\) for \(\lambda\in\mathbb T\).
The next lemma relates semi-regularity to approximation by
vectors in nearby kernels. For the analytic characterization
of semi-regularity underlying the first part of the proof, see
Mbekhta and Ouahab~\cite[Theorem~2.7]{MO}.

\begin{lemma}\label{lem:circle}
Let
\[
    K=\overline{\operatorname{span}
        \bigcup_{\mu\in\mathbb T}\ker S_\mu}
\]
and let \(V\) be the operator induced by \(T\) on \(X/K\).
Fix \(\lambda\in\mathbb T\) and suppose that
\(\operatorname{ran}S_\lambda\) is closed. Then \(S_\lambda\) is
semi-regular if and only if, for every \(x\in\ker S_\lambda\),
there exist \(\mu_j\in\mathbb T\setminus\{\lambda\}\) and
\(x_j\in\ker S_{\mu_j}\) such that
\[
    \mu_j\longrightarrow\lambda
    \qquad\text{and}\qquad
    x_j\longrightarrow x .
\]
In this case \(S_\lambda K=K\) and \(\lambda I-V\) is bounded below.
\end{lemma}

\begin{proof}
Suppose first that \(S_\lambda\) is semi-regular and put
\(H=\bigcap_{j\geq1}\operatorname{ran}S_\lambda^j\).
We claim that every preimage of a vector in \(H\) belongs to \(H\).
Indeed, if \(S_\lambda u\in H\), then for each \(j\geq1\) we can
write \(S_\lambda u=S_\lambda^{j+1}w\) for some \(w\in X\).
It follows that
\[
    u-S_\lambda^jw\in\ker S_\lambda
    \subseteq\operatorname{ran}S_\lambda^j ,
\]
and hence \(u\in H\).

Since \(\operatorname{ran}S_\lambda\) is closed, the open mapping
theorem gives \(M>0\) such that every \(v\in\operatorname{ran}S_\lambda\)
has a preimage of norm at most \(M\|v\|\). Starting with
\(u_0=x\in\ker S_\lambda\subseteq H\), we may therefore choose
successively \(u_{j+1}\in H\) so that
\[
    S_\lambda u_{j+1}=u_j,
    \qquad \|u_{j+1}\|\leq M\|u_j\|
    \qquad(j\geq0).
\]
For \(|\mu-\lambda|<1/M\), the series
\[
    u(\mu)=\sum_{j=0}^{\infty}(\lambda-\mu)^j u_j
\]
converges in \(X\) and satisfies
\(S_\lambda u(\mu)=(\lambda-\mu)u(\mu)\).
Thus \(Tu(\mu)=\mu u(\mu)\) and \(u(\mu)\to x\) as
\(\mu\to\lambda\). Taking \(\mu\) along the unit circle gives
the desired approximation.

Now assume that every \(x\in\ker S_\lambda\) admits such an
approximation. Since \(K\) is closed and contains \(\ker S_\lambda\),
the isomorphism
\[
    X/\ker S_\lambda\longrightarrow\operatorname{ran}S_\lambda,
    \qquad x+\ker S_\lambda\longmapsto S_\lambda x,
\]
maps the closed subspace \(K/\ker S_\lambda\) onto \(S_\lambda K\).
In particular, \(S_\lambda K\) is closed in \(X\). If
\(\mu\in\mathbb T\setminus\{\lambda\}\) and \(x\in\ker S_\mu\),
then
\[
    x=S_\lambda\bigl((\lambda-\mu)^{-1}x\bigr)\in S_\lambda K .
\]
By the approximation hypothesis, \(S_\lambda K\) also contains
\(\ker S_\lambda\). It follows from the definition and invariance
of \(K\) that \(S_\lambda K=K\). In particular,
\(\ker S_\lambda\subseteq K=S_\lambda^jK\) for every \(j\geq1\),
which proves semi-regularity.

Finally, the boundedness of the inverse of the above isomorphism
gives \(C>0\) such that, for every \(x\in X\) and \(k\in K\),
\[
    \operatorname{dist}(x,K)
    \leq\operatorname{dist}(x-k,\ker S_\lambda)
    \leq C\|S_\lambda x-S_\lambda k\|.
\]
Taking the infimum over \(k\in K\) and using \(S_\lambda K=K\),
we obtain
\[
    \|x+K\|_{X/K}
    \leq C\|(\lambda I-V)(x+K)\|_{X/K}.
    \qedhere
\]
\end{proof}

The subspace \(K\) in Lemma~\ref{lem:circle} is independent of
\(\lambda\). The next lemma transfers the resulting spectral
conditions on \(K\) and \(X/K\) to the corresponding difference
operators. The first assertion follows from
Hedlund's characterization of uniform expansivity
\cite[Theorem~1]{Hedlund} and the telescoping estimate in
\cite[Lemma~4.4]{Dragi}. For the second, see
\cite[Proposition~4.6]{MNST}.

\begin{lemma}\label{lem:transfer}
Let \(Y\) be a complex Banach space and \(B\in\operatorname{GL}(Y)\).
If \(\lambda I-B\) is bounded below for every \(\lambda\in\mathbb T\),
then \(D_B\) is bounded below on \(\ell^\infty(\mathbb Z,Y)\).
If \(\lambda I-B\) is surjective for every \(\lambda\in\mathbb T\),
then \(D_B\) is surjective on the same space.
\end{lemma}

\begin{proof}[Proof of Theorem~\ref{thm:bounded-periodic-shadowing}]
We shall prove the implications
\[
    \textup{(i)}\ \Longrightarrow\ \textup{(iii)}
    \ \Longrightarrow\ \textup{(ii)}
    \ \Longrightarrow\ \textup{(iv)}
    \ \Longrightarrow\ \textup{(i)}.
\]
In two of these steps we shall use the following observation.
Let \(B\in\mathcal L(Y)\), where \(Y\) is a Banach space, and
suppose that there exists \(a>0\) such that, for every \(u\in Y\),
one can find \(u'\in Y\) with
\begin{equation}\label{eq:improve}
    \|u-u'\|\leq a\|Bu\|,
    \qquad
    \|Bu'\|\leq\tfrac12\|Bu\|.
\end{equation}
Starting with \(u_0=u\) and applying \eqref{eq:improve} successively,
we obtain a sequence \((u_j)_{j\geq0}\) satisfying
\[
    \|Bu_j\|\leq 2^{-j}\|Bu\|,
    \qquad
    \|u_{j+1}-u_j\|\leq a2^{-j}\|Bu\|.
\]
It follows that \(u_j\) converges to some \(v\in\ker B\) with
\(\|u-v\|\leq 2a\|Bu\|\). In particular, the map
\(Y/\ker B\to Y\) given by \(u+\ker B\mapsto Bu\) is bounded
below, so \(\operatorname{ran}B\) is closed.

Suppose that \textup{(i)} holds. By Lemma~\ref{lem:closed},
\(C_b(T)<\infty\). Fix \(C>C_b(T)\) and choose an integer \(m>4C\).
Given \(p\geq1\) and \(z=(x_n)_{n\in\mathbb Z}\in\mathcal X_p\),
put \(d=\|D_Tz\|_\infty\) and choose \(y\in X\) as in
\eqref{eq:trace}. Although \(y\) need not be \(p\)-periodic,
each of the points \(T^{jp}y\) satisfies the same estimate as
\(y\), since \(x_{n+jp}=x_n\) for all \(n,j\in\mathbb Z\).
This suggests considering the average
\[
    y_m=\frac1m\sum_{j=0}^{m-1}T^{jp}y .
\]
By convexity, \(\|x_n-T^ny_m\|\leq Cd\) for every \(n\in\mathbb Z\).
Moreover, since \(x_{mp}=x_0\), we have
\[
    \|y_m-T^py_m\|
    =\frac1m\|y-T^{mp}y\|
    \leq\frac{\|y-x_0\|+\|x_{mp}-T^{mp}y\|}{m}
    \leq\frac{2Cd}{m}\leq\frac d2 .
\]

Let \(z'\) be the \(p\)-periodic extension of the block
\(y_m,Ty_m,\ldots,T^{p-1}y_m\). The only possible
error in each period occurs when the last term of the block is
followed by the first. Consequently,
\[
    \|z-z'\|_\infty\leq Cd,
    \qquad
    \|D_Tz'\|_\infty=\|y_m-T^py_m\|\leq\tfrac12 d .
\]
Thus \eqref{eq:improve} holds for \(B=D_T|_{\mathcal X_p}\) with
\(a=C\). By our initial observation, there exists \(y'\in X\)
with \(T^py'=y'\) and
\(\sup_{n\in\mathbb Z}\|x_n-T^ny'\|\leq2Cd\).
Since \(C\) is independent of \(p\), we have
\(\sup_{p\geq1}C_p(T)\leq2C\).
Lemma~\ref{lem:closed} now gives \textup{(iii)}, which in turn
implies \textup{(ii)}.

Assume next that \textup{(ii)} holds and choose \(\delta>0\)
corresponding to \(\varepsilon=1\). Set \(C=1/\delta\).
We first show that for every root of unity \(\zeta\) and every
\(x\in X\) there exists \(v\in\ker S_\zeta\) such that
\begin{equation}\label{eq:root-estimate}
    \|x-v\|\leq C\|S_\zeta x\|.
\end{equation}
If \(S_\zeta x=0\), take \(v=x\). Otherwise, the periodic sequence
\(z=(\zeta^n x)_{n\in\mathbb Z}\) satisfies
\[
    (D_Tz)_n=\zeta^n S_\zeta x,
    \qquad \|D_Tz\|_\infty=\|S_\zeta x\|.
\]
As in the proof of Lemma~\ref{lem:closed}, we apply periodic
shadowing to \(\delta z/\|S_\zeta x\|\) and rescale. This gives
a periodic point \(y\in X\) such that
\[
    \sup_{n\in\mathbb Z}\|\zeta^n x-T^ny\|
    \leq C\|S_\zeta x\|.
\]
The period of \(y\) may differ from the order of \(\zeta\).
Choosing a common multiple \(q\) of the two, we set
\[
    v=\frac1q\sum_{k=0}^{q-1}\zeta^{-k}T^ky .
\]
Since \(T^qy=y\) and \(\zeta^q=1\), we have
\[
    Tv=\frac{\zeta}{q}\sum_{k=1}^{q}\zeta^{-k}T^ky
       =\zeta v .
\]
Moreover,
\[
    \|x-v\|
    \leq\frac1q\sum_{k=0}^{q-1}\|\zeta^kx-T^ky\|
    \leq C\|S_\zeta x\|,
\]
as claimed.

The uniform estimate \eqref{eq:root-estimate} gives a lower
bound of \(1/C\) for the reduced minimum modulus of \(S_\zeta\)
at every root of unity. Since every point of \(\mathbb T\) is
a limit of distinct roots of unity, \textup{(iv)} follows from
Mbekhta and Ouahab~\cite[Theorem~3.2]{MO}. We give a direct
argument that uses the same iteration as above.

Fix \(\lambda\in\mathbb T\) and choose roots of unity
\(\zeta_j\ne\lambda\) tending to \(\lambda\). Given \(x\in X\),
choose \(v_j\in\ker S_{\zeta_j}\) as in \eqref{eq:root-estimate}.
Then
\[
    \|x-v_j\|
    \leq C\bigl(\|S_\lambda x\|+|\zeta_j-\lambda|\,\|x\|\bigr).
\]
In particular, \(v_j\to x\) whenever \(x\in\ker S_\lambda\).
In view of Lemma~\ref{lem:circle}, it remains to show that
\(\operatorname{ran}S_\lambda\) is closed.

For arbitrary \(x\in X\), the preceding estimate shows that
\((v_j)\) is bounded. Hence
\[
    \|S_\lambda v_j\|=|\lambda-\zeta_j|\,\|v_j\|
    \longrightarrow0 .
\]
If \(S_\lambda x\ne0\), we may therefore choose \(j\) large enough
that
\[
    \|x-v_j\|\leq 2C\|S_\lambda x\|,
    \qquad
    \|S_\lambda v_j\|\leq\tfrac12\|S_\lambda x\|.
\]
For \(x\in\ker S_\lambda\) we simply take \(x\) itself in place of
\(v_j\). Thus \eqref{eq:improve} holds for \(B=S_\lambda\) with
\(a=2C\), independently of \(\lambda\). The iteration gives
\begin{equation}\label{eq:circle-bound}
    \operatorname{dist}(x,\ker S_\lambda)
    \leq 4C\|S_\lambda x\|
    \qquad(x\in X,\ \lambda\in\mathbb T).
\end{equation}
In particular, \(\operatorname{ran}S_\lambda\) is closed.
Lemma~\ref{lem:circle} now yields \textup{(iv)}.

Finally, assume that \textup{(iv)} holds. Let \(K\) and \(V\)
be as in Lemma~\ref{lem:circle} and put \(R=T|_K\). Each
unimodular eigenspace is invariant under both \(T\) and
\(T^{-1}\), so \(T(K)=K\) and both \(R\) and \(V\) are invertible. For every
\(\lambda\in\mathbb T\), the operator \(\lambda I-R\) is surjective
and \(\lambda I-V\) is bounded below. By Lemma~\ref{lem:transfer},
\(D_R\) is surjective on \(\ell^\infty(\mathbb Z,K)\) and
\(D_V\) is bounded below on \(\ell^\infty(\mathbb Z,X/K)\).

To relate these operators to \(D_T\), consider the map
\[
    Q\colon\mathcal X\longrightarrow\ell^\infty(\mathbb Z,X/K),
    \qquad (x_n)_{n\in\mathbb Z}\longmapsto(x_n+K)_{n\in\mathbb Z}.
\]
It is a bounded surjection, since each coset admits a representative
of norm at most twice its quotient norm. Moreover,
\[
    QD_T=D_VQ,
    \qquad
    D_T(\ker Q)=\ker Q,
\]
where the second equality follows from
\(\ker Q=\ell^\infty(\mathbb Z,K)\) and the surjectivity of \(D_R\).
We claim that
\[
    \operatorname{ran}D_T=Q^{-1}(\operatorname{ran}D_V).
\]
One inclusion follows from \(QD_T=D_VQ\). For the other, suppose
that \(Qz\in\operatorname{ran}D_V\). Since \(Q\) is surjective,
we can write \(Qz=D_VQz_1\) for some \(z_1\in\mathcal X\).
Then \(z-D_Tz_1\in\ker Q\), so \(z-D_Tz_1=D_Tz_2\) for some
\(z_2\in\ker Q\). Hence \(z=D_T(z_1+z_2)\), as required.

Since \(D_V\) is bounded below, its range is closed. The preceding
identity shows that \(\operatorname{ran}D_T\) is closed as well.
By Lemma~\ref{lem:closed}, \(T\) has bounded shadowing. This proves
\textup{(i)} and completes the proof.
\end{proof}

\section{Bounded orbits and chain recurrence}
\label{sec:bounded-orbits}

The closed linear span \(K\) of the unimodular eigenvectors
of \(T\), introduced in Lemma~\ref{lem:circle}, played a central
role in the proof of Theorem~\ref{thm:bounded-periodic-shadowing}.
Our purpose in this section is to describe this subspace in
terms of bounded orbits and to establish its relation with
chain recurrence.

Recall that \(M=\overline{E^c(T)}\), where the closure is taken
in the norm of \(X\). Since \(T(E^c(T))=E^c(T)\), we have
\(T(M)=M\). We retain the notation
\[
    S_\lambda=\lambda I-T,\qquad
    K=\overline{\operatorname{span}
        \bigcup_{\lambda\in\mathbb T}\ker S_\lambda}.
\]

\begin{lemma}\label{lem:periodic-roots}
The following assertions are equivalent.
\begin{enumerate}
    \item[\textup{(i)}] \(T\) has periodic shadowing.

    \item[\textup{(ii)}] There exists \(C>0\) such that
    \begin{equation}\label{eq:periodic-roots}
        \operatorname{dist}(x,\ker S_\lambda)
        \leq C\|S_\lambda x\|
        \qquad (x\in X,\ \lambda\in\mathbb T).
    \end{equation}

    \item[\textup{(iii)}] There exists a closed subspace \(N\)
    of \(X\) with \(T(N)=N\) such that \(T|_N\) has the
    shadowing property and the operator induced by \(T\)
    on \(X/N\) is uniformly expansive.
\end{enumerate}
Moreover, whenever these conditions hold,
\(K=\overline{E^c(T)}\), and one may take \(N=K\) in
\textup{(iii)}.
\end{lemma}

\begin{proof}
Under \textup{(i)}, the estimate \eqref{eq:circle-bound} in
the proof of Theorem~\ref{thm:bounded-periodic-shadowing}
gives \textup{(ii)}.

Assume next that \textup{(ii)} holds. For every
\(\lambda\in\mathbb T\), the range of \(S_\lambda\) is closed.
Moreover, if \(x\in\ker S_\lambda\), then
\[
    \operatorname{dist}(x,\ker S_\mu)
    \leq C|\mu-\lambda|\,\|x\|
    \qquad(\mu\in\mathbb T).
\]
Thus, every vector in \(\ker S_\lambda\) can be approximated
by vectors belonging to the kernels at nearby points of the
unit circle. By Lemma~\ref{lem:circle}, we have
\(S_\lambda K=K\) and \(\lambda I-V\) is bounded below for
every \(\lambda\in\mathbb T\), where \(V\) denotes the operator
induced by \(T\) on \(X/K\).

Since \(K\) is the closed linear span of the unimodular
eigenvectors of \(T\), we have \(T(K)=K\). Consequently,
both \(T|_K\) and \(V\) are invertible. The spectral
characterizations of shadowing and uniform expansivity
therefore yield \textup{(iii)} with \(N=K\).

We now show that \(K=\overline{E^c(T)}\). Clearly, every
unimodular eigenvector of \(T\) belongs to \(E^c(T)\), so
that \(K\subseteq\overline{E^c(T)}\). On the other hand,
if \(x\in E^c(T)\), then
\[
    \sup_{n\in\mathbb Z}\|V^n(x+K)\|
    \leq\sup_{n\in\mathbb Z}\|T^nx\|<\infty.
\]
Since \(V\) is uniformly expansive, it follows that \(x+K=0\).
Hence \(E^c(T)\subseteq K\), proving the desired equality.

Finally, assume that \textup{(iii)} holds. Write \(R=T|_N\)
and let \(V\) denote the operator induced by \(T\) on \(X/N\).
Fix \(\lambda\in\mathbb T\). By the spectral characterizations
of shadowing and uniform expansivity, \(\lambda I-R\) is
surjective and \(\lambda I-V\) is bounded below. In particular,
\[
    S_\lambda N=N
    \qquad\text{and}\qquad
    \ker S_\lambda\subseteq N.
\]
It follows that
\[
    \ker S_\lambda\subseteq N=S_\lambda^jN
    \subseteq\operatorname{ran}S_\lambda^j
    \qquad\forall\,j\geq1.
\]

It remains to show that \(\operatorname{ran}S_\lambda\) is
closed. Let \(Q\colon X\to X/N\) be the canonical quotient
map. We claim that
\[
    \operatorname{ran}S_\lambda
    =Q^{-1}\bigl(\operatorname{ran}(\lambda I-V)\bigr).
\]
One inclusion follows from \(QS_\lambda=(\lambda I-V)Q\).
For the reverse inclusion, suppose that
\(Qx=(\lambda I-V)Qy\) for some \(y\in X\). Then
\(x-S_\lambda y\in N=S_\lambda N\), and hence
\(x\in\operatorname{ran}S_\lambda\).

Since \(\lambda I-V\) is bounded below, its range is closed.
The preceding identity therefore shows that
\(\operatorname{ran}S_\lambda\) is closed as well. Thus
\(S_\lambda\) is semi-regular for every \(\lambda\in\mathbb T\),
and Theorem~\ref{thm:bounded-periodic-shadowing} yields
\textup{(i)}.
\end{proof}

The preceding lemma yields an alternative proof of the
characterization of bounded shadowing obtained by
Dragi\v{c}evi\'c~\cite[Theorem~4.1]{Dragi}. Our approach,
based on the semi-regularity of \(\lambda I-T\) along the
unit circle, also allows us to identify the closure of the
subspace of points with bounded orbits with both the closure
of the periodic points and the chain recurrent set.

\begin{corollary}\label{cor:parts}
Let \(X\) be a complex Banach space and let
\(T\in\operatorname{GL}(X)\). Set \(M=\overline{E^c(T)}\),
let \(R=T|_M\) and let \(A\) denote the operator induced by
\(T\) on \(X/M\). Then \(T\) has bounded shadowing if and only
if \(R\) has the shadowing property and \(A\) is uniformly
expansive. Moreover, whenever these conditions hold,
\[
    M=\overline{\operatorname{Per}(T)}=\operatorname{CR}(T),
\]
where \(\operatorname{CR}(T)\) denotes the chain recurrent
set of \(T\).
\end{corollary}

\begin{proof}
Observe first that \(T(E^c(T))=E^c(T)\), so that \(T(M)=M\).
In particular, both \(R\) and \(A\) are invertible.
The equivalence follows from
Theorem~\ref{thm:bounded-periodic-shadowing} and
Lemma~\ref{lem:periodic-roots}, taking \(N=M\) in
\textup{(iii)}.

Assume now that \(T\) has bounded shadowing. By
Lemma~\ref{lem:periodic-roots},
\[
    M=\overline{\operatorname{span}
        \bigcup_{\lambda\in\mathbb T}\ker S_\lambda}.
\]
If \(x\in\ker S_\lambda\), choose roots of unity \(\zeta_j\)
tending to \(\lambda\). By \eqref{eq:periodic-roots},
\[
    \operatorname{dist}(x,\ker S_{\zeta_j})
    \leq C|\zeta_j-\lambda|\,\|x\|\longrightarrow0.
\]
Thus \(x\) is a limit of vectors in \(\ker S_{\zeta_j}\).

Since these vectors are periodic and finite sums of periodic
points are periodic, we obtain
\(M\subseteq\overline{\operatorname{Per}(T)}\).
The reverse inclusion follows from
\(\operatorname{Per}(T)\subseteq E^c(T)\).

It remains to identify \(M\) with the chain recurrent set
of \(T\). Recall that \(x\in X\) is chain recurrent if, for
every \(\delta>0\), there exists a finite
\(\delta\)-pseudo-orbit of positive length beginning and
ending at \(x\).

Fix \(x\in\operatorname{CR}(T)\) and \(\varepsilon>0\).
Choose \(\delta>0\) corresponding to \(\varepsilon\) in the
definition of bounded shadowing. By chain recurrence, there
exists a finite \(\delta\)-pseudo-orbit
\(x_0,x_1,\ldots,x_p\) with \(x_0=x_p=x\).
Repeating the block \(x_0,\ldots,x_{p-1}\) periodically gives
a bounded \(\delta\)-pseudo-orbit of \(T\). Hence there exists
\(y\in E^c(T)\) such that \(\|x-y\|<\varepsilon\).
Consequently, \(\operatorname{CR}(T)\subseteq M\).

Finally, since the chain recurrent set is closed and contains
every periodic point, we have
\[
    M=\overline{\operatorname{Per}(T)}
    \subseteq\operatorname{CR}(T)\subseteq M,
\]
which completes the proof.
\end{proof}

\section{Exponential decay and frequent hypercyclicity}
\label{sec:decay}

For invertible operators with the shadowing property on complex
Banach spaces, Arbieto~\cite[Theorem~3.5(a)]{Arbieto} proved
that points whose orbits decay exponentially in both time
directions are dense in \(E^c(T)\) in the norm of \(X\).
Under bounded shadowing, this conclusion already follows by
applying Arbieto's theorem to \(R=T|_M\). Indeed, \(R\) has
the shadowing property by Corollary~\ref{cor:parts} and
\(E^c(R)=E^c(T)\). We shall need a version that allows finitely
many prescribed errors. In Section~\ref{sec:orbital}, a single
such error will allow us to join the zero orbit to a prescribed
periodic orbit.

\begin{lemma}\label{lem:decay}
Suppose that \(T\) has bounded shadowing and let
\(z=(x_n)_{n\in\mathbb Z}\in\mathcal X\) be such that
\(x_{n+1}=Tx_n\) for all but finitely many \(n\in\mathbb Z\).
Then, for every \(\varepsilon>0\), there exists
\(\widetilde z=(\widetilde x_n)_{n\in\mathbb Z}\in\mathcal X\)
satisfying
\[
    D_T\widetilde z=D_Tz,
    \qquad \|\widetilde x_0-x_0\|<\varepsilon
\]
and
\[
    \|\widetilde x_n\|\leq A\rho^{|n|}
    \qquad\forall\,n\in\mathbb Z,
\]
for some \(A>0\) and \(0<\rho<1\).
\end{lemma}

\begin{proof}
By Lemma~\ref{lem:closed}, \(C_b(T)<\infty\). Fix
\(C>C_b(T)\). Thus, for every \(z'\in\mathcal X\), there
exists \(w\in\ker D_T\) such that
\begin{equation}\label{eq:orbit-correction}
    \|z'-w\|_\infty\leq C\|D_Tz'\|_\infty.
\end{equation}
The idea is to apply this estimate successively to suitable
truncations of \(z\), reducing the size of its tails while
preserving the prescribed errors.

By assumption, there exists an integer \(r_0\geq1\) such that
\[
    x_{n+1}=Tx_n
    \qquad\text{whenever } |n|>r_0.
\]
Choose an integer \(N>C\) sufficiently large that
\[
    \frac{q}{1-q}\|z\|_\infty<\varepsilon,
    \qquad\text{where } q=\frac{C}{N},
\]
and put \(r_j=r_0+jN\) for every \(j\geq0\).
For each \(j\geq0\), define \(\chi_j\colon\mathbb Z\to[0,1]\)
by
\[
    \chi_j(n)=
    \begin{cases}
        0, & |n|\leq r_j,\\[2mm]
        \dfrac{|n|-r_j}{N}, & r_j<|n|<r_{j+1},\\[2mm]
        1, & |n|\geq r_{j+1}.
    \end{cases}
\]

We construct inductively a sequence \((z^{(j)})_{j\geq0}\)
in \(\mathcal X\), starting with \(z^{(0)}=z\).
Suppose that \(z^{(j)}=(x_n^{(j)})_{n\in\mathbb Z}\) has
been chosen so that \(D_Tz^{(j)}=D_Tz\), and put
\[
    a_j=\sup_{|n|\geq r_j}\|x_n^{(j)}\|.
\]
Consider the sequence
\(\chi_jz^{(j)}=(\chi_j(n)x_n^{(j)})_{n\in\mathbb Z}\).
For every \(n\in\mathbb Z\), we have
\[
    \begin{aligned}
    \bigl(D_T(\chi_jz^{(j)})\bigr)_n
    &=\chi_j(n+1)x_{n+1}^{(j)}
      -\chi_j(n)Tx_n^{(j)}\\
    &=\bigl(\chi_j(n+1)-\chi_j(n)\bigr)x_{n+1}^{(j)}
      +\chi_j(n)(x_{n+1}-Tx_n).
    \end{aligned}
\]
Since \(\chi_j(n)=0\) whenever \(|n|\leq r_0\) and
\(x_{n+1}=Tx_n\) whenever \(|n|>r_0\), the last term vanishes
for every \(n\in\mathbb Z\). Moreover,
\[
    |\chi_j(n+1)-\chi_j(n)|\leq\frac1N,
\]
and the difference on the left-hand side vanishes whenever
\(|n+1|<r_j\). Consequently,
\[
    \|D_T(\chi_jz^{(j)})\|_\infty\leq\frac{a_j}{N}.
\]

It follows from \eqref{eq:orbit-correction} that there exists
\(w^{(j)}\in\ker D_T\) such that
\[
    \|\chi_jz^{(j)}-w^{(j)}\|_\infty\leq q a_j.
\]
Set \(z^{(j+1)}=z^{(j)}-w^{(j)}\). Since \(w^{(j)}\in\ker D_T\),
we have \(D_Tz^{(j+1)}=D_Tz\). Furthermore, the fact that
\(\chi_j(n)=1\) for \(|n|\geq r_{j+1}\) and \(\chi_j(0)=0\)
yields
\[
    a_{j+1}\leq q a_j,
    \qquad
    \|x_0^{(j+1)}-x_0^{(j)}\|\leq q a_j.
\]
On the other hand, since
\(\|\chi_jz^{(j)}\|_\infty\leq a_j\), we obtain
\[
    \|z^{(j+1)}-z^{(j)}\|_\infty
    =\|w^{(j)}\|_\infty
    \leq(1+q)a_j
    \leq(1+q)q^j\|z\|_\infty.
\]
As \(0<q<1\), the sequence \((z^{(j)})_{j\geq0}\) converges
in \(\mathcal X\) to some
\(\widetilde z=(\widetilde x_n)_{n\in\mathbb Z}\).
By continuity of \(D_T\), we have \(D_T\widetilde z=D_Tz\).
Moreover,
\[
    \|\widetilde x_0-x_0\|
    \leq\sum_{j=0}^{\infty}q a_j
    \leq\frac{q}{1-q}\|z\|_\infty<\varepsilon.
\]

It remains to establish the exponential decay of
\(\widetilde z\). For every \(j\geq0\), we have
\[
    \begin{aligned}
    \sup_{|n|\geq r_j}\|\widetilde x_n\|
    &\leq a_j+\|\widetilde z-z^{(j)}\|_\infty\\
    &\leq q^j\|z\|_\infty
       +(1+q)\sum_{k=j}^{\infty}q^k\|z\|_\infty\\
    &=\frac{2q^j}{1-q}\|z\|_\infty.
    \end{aligned}
\]
Put \(\rho=q^{1/N}\). Whenever
\(r_j\leq |n|<r_{j+1}\), we have
\[
    q^j=\rho^{r_j-r_0}
    \leq \rho^{-r_0-N}\rho^{|n|}.
\]
The desired estimate follows by choosing \(A>0\) sufficiently
large to account for the finitely many indices \(|n|<r_0\).
\end{proof}

When \(z\in\ker D_T\), the approximating sequence obtained
in Lemma~\ref{lem:decay} also belongs to \(\ker D_T\).
Consequently, every point of \(E^c(T)\) can be approximated
in the norm of \(X\) by points whose orbits decay exponentially
in both time directions. This observation provides a natural
connection between bounded shadowing and frequent
hypercyclicity.

Recall that an operator \(T\) on a separable Banach space \(X\)
is said to be \emph{frequently hypercyclic} if there exists
\(x\in X\) such that, for every nonempty open subset \(U\)
of \(X\),
\[
    \liminf_{N\to\infty}
    \frac{1}{N}\#\{0\leq n<N:T^nx\in U\}>0.
\]
We use the Frequent Hypercyclicity Criterion of Bayart and
Grivaux~\cite{bayart2006frequently} in the form due to Bonilla
and Grosse-Erdmann~\cite[Theorem~2.1]{BGE}. In the invertible
setting, \(T\) satisfies this criterion if there exists a
dense subset \(X_0\) of \(X\) such that, for every \(x\in X_0\),
both series
\[
    \sum_{n=0}^{\infty}T^nx
    \qquad\text{and}\qquad
    \sum_{n=0}^{\infty}T^{-n}x
\]
converge unconditionally in \(X\). One may always require
\(T(X_0)=X_0\) by replacing \(X_0\) with
\(\bigcup_{k\in\mathbb Z}T^kX_0\).
We call \(T\) \emph{Devaney chaotic} if it is hypercyclic
and its periodic points are dense.

\begin{corollary}\label{cor:fhc}
Suppose that \(T\) has bounded shadowing. If
\(M=\overline{E^c(T)}\ne\{0\}\) is separable, then \(T|_M\)
satisfies the Frequent Hypercyclicity Criterion.

In particular, if \(X\) is nonzero and separable, the following
assertions are equivalent.
\begin{enumerate}
    \item[\textup{(i)}] \(\overline{E^c(T)}=X\).

    \item[\textup{(ii)}] \(T\) satisfies the Frequent
    Hypercyclicity Criterion.

    \item[\textup{(iii)}] \(T\) is frequently hypercyclic.

    \item[\textup{(iv)}] \(T\) is hypercyclic.

    \item[\textup{(v)}] \(T\) is Devaney chaotic.

    \item[\textup{(vi)}] \(T\) is chain recurrent.
\end{enumerate}
\end{corollary}

\begin{proof}
Put \(R=T|_M\) and consider the subspace
\[
    M_0=\left\{x\in M:
        \sum_{n\in\mathbb Z}\|T^nx\|<\infty\right\}.
\]
Clearly, \(T(M_0)=M_0\). We claim that \(M_0\) is dense
in \(M\).

Indeed, fix \(x\in E^c(T)\) and \(\varepsilon>0\).
Since \(z=(T^nx)_{n\in\mathbb Z}\in\ker D_T\), it follows
from Lemma~\ref{lem:decay} that there exists \(y\in X\)
such that \(\|x-y\|<\varepsilon\) and
\[
    \|T^ny\|\leq A\rho^{|n|}
    \qquad\forall\,n\in\mathbb Z,
\]
for some \(A>0\) and \(0<\rho<1\).
In particular, \(y\in E^c(T)\) and
\[
    \sum_{n\in\mathbb Z}\|T^ny\|
    \leq A\frac{1+\rho}{1-\rho}<\infty.
\]
Hence \(y\in M_0\), proving the claim.

If \(M\ne\{0\}\), then \(M\) is necessarily infinite-dimensional.
Indeed, in finite dimension the density of \(M_0\) would give
\(M_0=M\), whereas no nonzero eigenvector of \(R\) can belong
to \(M_0\).

For every \(x\in M_0\), both series
\[
    \sum_{n=0}^{\infty}R^nx
    \qquad\text{and}\qquad
    \sum_{n=0}^{\infty}R^{-n}x
\]
converge absolutely, and hence unconditionally, in \(M\).
This proves the first assertion.

Suppose now that \(X\) is nonzero and separable.
The implication \textup{(i)}\(\Rightarrow\)\textup{(ii)}
follows from the first assertion, while
\textup{(ii)}\(\Rightarrow\)\textup{(iii)} follows from
\cite[Theorem~2.1]{BGE}. Clearly, \textup{(iii)} implies
\textup{(iv)}.

Suppose that \textup{(iv)} holds. Every hypercyclic operator
is chain transitive, so Corollary~\ref{cor:parts} yields
\[
    X=\operatorname{CR}(T)=\overline{\operatorname{Per}(T)}.
\]
Thus, \(T\) is Devaney chaotic, proving \textup{(v)}.
Since the chain recurrent set is closed and contains every
periodic point, \textup{(v)} implies \textup{(vi)}.
Finally, another application of Corollary~\ref{cor:parts}
gives \textup{(vi)}\(\Rightarrow\)\textup{(i)}, completing
the proof.
\end{proof}

\begin{remark}
Antunes, Mantovani and Var\~ao~\cite[Theorem~A]{AMV}
proved that every chain transitive operator with the positive shadowing property
on a separable infinite-dimensional Banach space is
topologically mixing and frequently hypercyclic.
\end{remark}

\section{The bilateral shift in the orbital space}
\label{sec:orbital}

Under bounded shadowing, Lemma~\ref{lem:decay}
allows us to approximate each point of \(E^c(T)\) in the norm
of \(X\) by points whose orbits decay exponentially in both
time directions. We now compare points along their entire orbits.
For \(x\in E^c(T)\), put
\[
    \|x\|_T=\sup_{n\in\mathbb Z}\|T^nx\|.
\]
The map \(x\mapsto(T^nx)_{n\in\mathbb Z}\) identifies the
\emph{orbital space} \((E^c(T),\|\cdot\|_T)\) isometrically
with \(\ker D_T\). In particular, the orbital space is a Banach
space and the restriction \(U\) of \(T\) to this space is a
surjective isometry. Let \(S\) denote the bilateral shift on
\(\ell^\infty(\mathbb Z)\) given by \((Sa)_n=a_{n+1}\).

Our aim is to realize \(S\) on a complemented invariant subspace
of the orbital space containing the orbit of a prescribed periodic
point. The construction starts with a vector \(u\) satisfying
\(\sum_{n\in\mathbb Z}\|T^nu\|<\infty\). For every
\(a\in\ell^\infty(\mathbb Z)\), the series
\[
    \sum_{k\in\mathbb Z}a_kT^{-k}u
\]
converges absolutely in \(X\). If \(g\in X^*\) satisfies
\(g(T^nu)=\delta_{n0}\) for every \(n\in\mathbb Z\), then
applying \(g\) to the \(m\)-th iterate of the sum recovers
\(a_m\). The next lemma allows us to choose \(u\) and \(g\)
so that a given vector \(v\) with an exponentially decaying
orbit admits such a representation. The normalization is
related to that of Grivaux~\cite[Section~4.2]{Grivaux}.

\begin{lemma}\label{lem:normalise}
Suppose that \(v\in X\setminus\{0\}\) satisfies
\(\|T^nv\|\leq A\rho^{|n|}\) for every \(n\in\mathbb Z\),
where \(A>0\) and \(0<\rho<1\). Then there exist \(u\in X\)
and \(g\in X^*\) such that
\begin{gather}
    \sum_{n\in\mathbb Z}\|T^nu\|<\infty,
    \qquad g(T^nu)=\delta_{n0}\quad(n\in\mathbb Z),
    \label{eq:delta}\\
    v=\sum_{k\in\mathbb Z}g(T^kv)T^{-k}u.
    \label{eq:recover-vector}
\end{gather}
Moreover, the series \(\sum_{n\in\mathbb Z}\zeta^{-n}T^nu\)
defines a nonvanishing holomorphic eigenvector field on an
open annulus containing \(\mathbb T\).
\end{lemma}

\begin{proof}
The series
\[
    F(\zeta)=\sum_{n\in\mathbb Z}\zeta^{-n}T^nv
\]
converges absolutely and locally uniformly on the annulus
\(\rho<|\zeta|<\rho^{-1}\). Thus \(F\) is holomorphic there and
\(TF(\zeta)=\zeta F(\zeta)\). We seek a factorization
\(F=g(F)V\) with \(g(V)=1\) on an annulus containing \(\mathbb T\).

Choose \(f\in X^*\) with \(f(v)\ne0\). The constant Laurent
coefficient of \(f\circ F\) is \(f(v)\), so \(f\circ F\) has only
finitely many zeros on \(\mathbb T\). The same holds for \(F\).
At each zero \(\lambda\) of \(F\) on \(\mathbb T\), divide out
the factor \((\zeta-\lambda)^{m_\lambda}\), where \(m_\lambda\)
is the order of vanishing of \(F\) at \(\lambda\). Removing the
resulting singularities gives a holomorphic map \(G\) satisfying
\[
    TG(\zeta)=\zeta G(\zeta),
    \qquad G(\zeta)\ne0\quad(\zeta\in\mathbb T).
\]

By the Hahn--Banach theorem and compactness, there exist
\(f_1,\ldots,f_s\in X^*\) such that
\[
    b(\zeta)=\sum_{i=1}^s |f_i(G(\zeta))|^2>0
    \qquad(\zeta\in\mathbb T).
\]
Choose Laurent polynomials \(p_i\) approximating
\(\overline{f_i(G(\zeta))}\) uniformly on \(\mathbb T\) so closely
that
\[
    \left|\sum_{i=1}^s p_i(\zeta)f_i(G(\zeta))-b(\zeta)\right|
    <\tfrac12\min_{\mathbb T}b
    \qquad(\zeta\in\mathbb T).
\]
For instance, we may conjugate the partial Laurent sums of
\(f_i\circ G\) on \(\mathbb T\), using \(\bar\zeta=\zeta^{-1}\).

Put \(g=\sum_{i=1}^s f_i\circ p_i(T)\). Since \(T\) is invertible,
\(p_i(T)G(\zeta)=p_i(\zeta)G(\zeta)\), so the last estimate shows
that \(g(G(\zeta))\ne0\) on \(\mathbb T\). By compactness this
remains true on a smaller annulus containing \(\mathbb T\).
On this annulus set
\[
    V(\zeta)=\frac{G(\zeta)}{g(G(\zeta))}.
\]
Then \(TV(\zeta)=\zeta V(\zeta)\) and \(g(V(\zeta))=1\).
Since \(F\) is a scalar multiple of \(G\) at every point, we also
have \(F(\zeta)=g(F(\zeta))V(\zeta)\), including at the zeros
of \(F\).

Write \(V(\zeta)=\sum_{n\in\mathbb Z}u_n\zeta^{-n}\) and put
\(u=u_0\). Comparing Laurent coefficients gives
\(Tu_n=u_{n+1}\), whence \(u_n=T^nu\) for every \(n\in\mathbb Z\).
By construction, this Laurent series represents a nonvanishing
holomorphic eigenvector field on an annulus containing
\(\mathbb T\). Absolute convergence on \(\mathbb T\) and the identity
\(g(V(\zeta))=1\) give \eqref{eq:delta}. Both Laurent series
in the product \(g(F)V\) converge absolutely on \(\mathbb T\).
Comparing constant coefficients in \(F=g(F)V\) therefore gives
\[
    v=\sum_{k\in\mathbb Z}g(T^kv)T^{-k}u.
    \qedhere
\]
\end{proof}

We now use Lemma~\ref{lem:decay} to represent a nonzero
\(p\)-periodic point \(x\) in the form
\[
    x=\sum_{j\in\mathbb Z}T^{jp}v,
\]
where the orbit of \(v\) decays exponentially in both time
directions. The key is to join the zero orbit to the orbit
of \(x\) by allowing a single error.

\begin{proposition}\label{prop:shift}
Suppose that \(T\) has bounded shadowing and
\(E^c(T)\ne\{0\}\). For every \(x\in\operatorname{Per}(T)\)
there exist \(u\in E^c(T)\) and \(g\in X^*\) with
\(\sum_{n\in\mathbb Z}\|T^nu\|<\infty\) such that the maps
\[
    \begin{aligned}
    L\colon\ell^\infty(\mathbb Z)
        &\longrightarrow (E^c(T),\|\cdot\|_T),
        & La&=\sum_{k\in\mathbb Z}a_kT^{-k}u,\\
    J\colon(E^c(T),\|\cdot\|_T)
        &\longrightarrow\ell^\infty(\mathbb Z),
        & (Jy)_k&=g(T^ky)
    \end{aligned}
\]
are bounded and linear, where the series defining \(La\)
converges absolutely in \(X\). Moreover,
\begin{equation}\label{eq:coding}
    JL=I,\qquad UL=LS,\qquad JU=SJ,\qquad LJx=x.
\end{equation}
In particular, \(LJ\) is a projection onto \(\operatorname{ran}L\)
commuting with \(U\). Its range contains the orbit of \(x\),
and \(U|_{\operatorname{ran}L}\) is similar to \(S\).
On bounded subsets of \(\ell^\infty(\mathbb Z)\), \(L\) is
continuous from the topology of pointwise convergence to the
norm topology of \(X\).
\end{proposition}

\begin{proof}
By Corollary~\ref{cor:parts}, \(T\) has a nonzero periodic point.
It therefore suffices to prove the assertion for \(x\ne0\),
since the resulting projection also fixes the origin. Fix \(p\geq1\) such that
\(T^px=x\). Consider \(z=(x_n)_{n\in\mathbb Z}\) given by
\[
    x_n=
    \begin{cases}
        0, & n<0,\\
        T^nx, & n\geq0.
    \end{cases}
\]
This sequence is bounded and its only error is
\((D_Tz)_{-1}=x\). By Lemma~\ref{lem:decay}, there exists an
exponentially decaying sequence \(\widetilde z\) with
\(D_T\widetilde z=D_Tz\). Thus
\(z-\widetilde z=(T^ny)_{n\in\mathbb Z}\) for some \(y\in X\),
and consequently
\[
    \|T^ny\|\leq A\rho^{|n|}\quad(n<0),
    \qquad
    \|T^ny-T^nx\|\leq A\rho^n\quad(n\geq0)
\]
for some \(A>0\) and \(0<\rho<1\).

Put \(v=y-T^{-p}y\). For \(n<0\) both terms in
\(T^nv=T^ny-T^{n-p}y\) decay exponentially as \(n\to-\infty\).
For \(n\geq p\), periodicity gives
\[
    T^nv=(T^ny-T^nx)-(T^{n-p}y-T^{n-p}x).
\]
Thus the orbit of \(v\) decays exponentially in both directions.
Moreover, the sums
\begin{equation}\label{eq:periodise}
    x_N=\sum_{j=-N}^{N}T^{jp}v
       =T^{Np}y-T^{-(N+1)p}y
       \longrightarrow x
       \quad\text{in }X
\end{equation}
show that \(v\ne0\).

Apply Lemma~\ref{lem:normalise} to \(v\), and define \(L\) and
\(J\) as in the statement. By \eqref{eq:delta}, \(u\in E^c(T)\)
and the series for \(La\) converges absolutely in \(X\). For
each \(m\in\mathbb Z\),
\[
    T^mLa=\sum_{k\in\mathbb Z}a_kT^{m-k}u,
    \qquad
    \|T^mLa\|\leq\|a\|_\infty\sum_{n\in\mathbb Z}\|T^nu\|.
\]
Taking the supremum over \(m\) proves the boundedness of \(L\)
for the orbital norm. Also, \(\|Jy\|_\infty\leq\|g\|\|y\|_T\).
Applying \(g\) to the series for \(T^mLa\) and using
\eqref{eq:delta}, we obtain
\[
    (JLa)_m=\sum_{k\in\mathbb Z}a_k g(T^{m-k}u)=a_m.
\]
Reindexing gives \(UL=LS\), and \(JU=SJ\) follows from the
definition of \(J\). Thus \(LJ\) is a projection onto
\(\operatorname{ran}L\) commuting with \(U\), and \(L\) is an
isomorphism onto its range with inverse \(J|_{\operatorname{ran}L}\).
In particular, \(U|_{\operatorname{ran}L}\) is similar to \(S\).

The convergence in \eqref{eq:periodise} takes place in \(X\).
To pass to the limit, we use the continuity of \(L\) on bounded
sets for the topology of pointwise convergence.
Indeed, for every \(b>0\),
\[
    \sup_{\|a\|_\infty\leq b}
    \left\|La-\sum_{|k|\leq N}a_kT^{-k}u\right\|
    \leq b\sum_{|k|>N}\|T^{-k}u\|\longrightarrow0.
\]
Since each partial sum depends continuously on finitely many
coordinates, the asserted continuity follows.

It remains to show that \(LJx=x\). By \eqref{eq:recover-vector},
\(LJv=v\). Since \(LJ\) commutes with \(U\) and \(U^{-1}\), this gives
\(LJx_N=x_N\) for every \(N\). Now \(Jx_N\to Jx\) pointwise
by \eqref{eq:periodise}, since \(g\circ T^m\in X^*\) for each
\(m\in\mathbb Z\). Moreover,
\[
    \|x_N\|_T
    \leq\sup_{m\in\mathbb Z}\sum_{j=-N}^{N}\|T^{m+jp}v\|
    \leq\sum_{n\in\mathbb Z}\|T^nv\|.
\]
Hence \((Jx_N)\) is bounded in \(\ell^\infty(\mathbb Z)\).
The continuity just proved yields
\[
    LJx=\lim_{N\to\infty}LJx_N=\lim_{N\to\infty}x_N=x
    \qquad\text{in }X.
\]
Since \(LJ\) commutes with \(U\), it fixes the entire orbit of \(x\).
\end{proof}

\section{Periodic shadowing for bilateral weighted shifts}
\label{sec:shifts}

The eigenvector fields used in Section~\ref{sec:orbital} also
arise in the study of weighted shifts. Bernardes and
Peris~\cite[Problem~C]{bernardes2024shadowing} asked for a
characterization of periodic shadowing for bilateral weighted
shifts on Banach sequence spaces. For invertible shifts, the
description of \(M\) in Lemma~\ref{lem:periodic-roots} reduces
the problem to identifying the closed linear span of the
unimodular eigenvectors.

Let \(X\) be a Banach space of complex sequences indexed by
\(\mathbb Z\) with continuous coordinate functionals. Suppose
that \(w=(w_j)_{j\in\mathbb Z}\) is a sequence of nonzero
scalars for which the bilateral weighted backward shift
\[
    (B_wx)_j=w_{j+1}x_{j+1}
    \qquad(j\in\mathbb Z)
\]
defines an automorphism of \(X\). Whenever
\(c_{00}(\mathbb Z)\subseteq X\), put
\(X_0=\overline{c_{00}(\mathbb Z)}^{\,X}\). Since both \(B_w\)
and \(B_w^{-1}\) preserve finitely supported sequences,
\(B_w(X_0)=X_0\). We do not assume that the canonical vectors
form a basis of \(X\).

\begin{proposition}\label{prop:weights}
The shift \(B_w\) has periodic shadowing if and only if at least
one of the following conditions holds.
\begin{enumerate}
    \item[\textup{(i)}] \(B_w\) is uniformly expansive.

    \item[\textup{(ii)}] \(c_{00}(\mathbb Z)\subseteq X\), the
    restriction \(B_w|_{X_0}\) has the shadowing property, and the
    operator induced by \(B_w\) on \(X/X_0\) is uniformly expansive.
\end{enumerate}
If \(B_w\) has periodic shadowing and \(E^c(B_w)\ne\{0\}\), then
\(\overline{E^c(B_w)}=X_0\).
\end{proposition}

\begin{proof}
Suppose that \(B_w\) has periodic shadowing and put
\(M=\overline{E^c(B_w)}\). By
Theorem~\ref{thm:bounded-periodic-shadowing} and
Corollary~\ref{cor:parts}, the restriction of \(B_w\) to \(M\)
has the shadowing property and the operator induced on \(X/M\)
is uniformly expansive. If \(M=\{0\}\), we obtain \textup{(i)}.
Suppose, therefore, that \(M\ne\{0\}\).

Set \(s_0=1\) and define \(s_j\) in both directions by the
recurrence \(w_{j+1}s_{j+1}=s_j\). For \(\lambda\ne0\), the
equation \(B_wx=\lambda x\) determines \(x\) from its zeroth
coordinate. Indeed,
\begin{equation}\label{eq:shift-coordinates}
    x_j=x_0s_j\lambda^j\qquad(j\in\mathbb Z).
\end{equation}

Choose \(x\in E^c(B_w)\setminus\{0\}\). Applying
Lemma~\ref{lem:decay} to \((B_w^nx)_{n\in\mathbb Z}\) with
\(0<\varepsilon<\|x\|\), we obtain a nonzero vector \(v\)
whose orbit decays exponentially in both directions.
By Lemma~\ref{lem:normalise}, there exist \(u\in E^c(B_w)\)
and an open annulus about \(\mathbb T\) on which
\[
    F(\lambda)=\sum_{n\in\mathbb Z}\lambda^{-n}B_w^nu
\]
is holomorphic, never vanishes and satisfies
\(B_wF(\lambda)=\lambda F(\lambda)\). Since \(M\) is closed
and contains every \(B_w^nu\), the map \(F\) takes its values
in \(M\).

By \eqref{eq:shift-coordinates}, the zeroth coordinate
\(F_0(\lambda)\) never vanishes. Dividing by this coordinate
gives the \(M\)-valued holomorphic map
\begin{equation}\label{eq:shift-field}
    h(\lambda)=\frac{F(\lambda)}{F_0(\lambda)}
              =(s_j\lambda^j)_{j\in\mathbb Z}.
\end{equation}
Write \(h(\lambda)=\sum_{j\in\mathbb Z}a_j\lambda^j\).
Applying the \(k\)-th coordinate functional and comparing
Laurent coefficients gives \((a_j)_k=s_k\delta_{jk}\).
Thus \(a_j=s_je_j\in M\), and \(s_j\ne0\) for all \(j\).
It follows that \(c_{00}(\mathbb Z)\subseteq M\) and
\(X_0\subseteq M\).

For the reverse inclusion, the Laurent series converges in \(X\)
at every \(\lambda\in\mathbb T\), so \(h(\lambda)\in X_0\).
By \eqref{eq:shift-coordinates}, \(h(\lambda)\) spans
\(\ker(\lambda I-B_w)\). Lemma~\ref{lem:periodic-roots} gives
\[
    M=\overline{\operatorname{span}}\{h(\lambda):\lambda\in\mathbb T\}
    \subseteq X_0.
\]
Thus \(M=X_0\), which proves \textup{(ii)}.

For the reverse implication, take \(N=\{0\}\) in case
\textup{(i)} and \(N=X_0\) in case \textup{(ii)}. In either
case, \(B_w(N)=N\), and Lemma~\ref{lem:periodic-roots}
gives periodic shadowing.
\end{proof}

On the classical sequence spaces, Hevessy and
Raunig~\cite[Theorem~4.11]{HR} showed that periodic shadowing
and shadowing coincide whenever \(B_w\) has a nonzero periodic
point. In the absence of such points, Proposition~\ref{prop:weights}
and Corollary~\ref{cor:parts} show that periodic shadowing is
equivalent to uniform expansivity. A diagonal change of
coordinates gives a single closed range condition covering
both cases.

\begin{corollary}\label{cor:shiftrange}
Let \(B_w\) be an invertible bilateral weighted backward shift
on \(c_0(\mathbb Z)\) or \(\ell^p(\mathbb Z)\), \(1\leq p<\infty\).
The following assertions are equivalent.
\begin{enumerate}
    \item[\textup{(i)}] \(B_w\) has periodic shadowing.
    \item[\textup{(ii)}] \(B_w\) has the shadowing property
    or is uniformly expansive.
    \item[\textup{(iii)}] \(\operatorname{ran}(I-B_w)\) is closed.
\end{enumerate}
\end{corollary}

\begin{proof}
Since \(X_0=X\), Proposition~\ref{prop:weights} gives the
equivalence of \textup{(i)} and \textup{(ii)}.

If \textup{(i)} holds, the estimate \eqref{eq:periodic-roots}
at \(\lambda=1\) yields \textup{(iii)}. Suppose now that
\textup{(iii)} holds. By the bounded inverse theorem applied
to the map induced by \(I-B_w\) on \(X/\ker(I-B_w)\), there exists
\(C>0\) such that
\[
    \operatorname{dist}(x,\ker(I-B_w))\leq C\|(I-B_w)x\|
    \qquad(x\in X).
\]
For \(\lambda\in\mathbb T\), the isometry
\((\Delta_\lambda x)_j=\lambda^j x_j\) satisfies
\[
    \Delta_\lambda^{-1}(\lambda I-B_w)\Delta_\lambda
    =\lambda(I-B_w).
\]
In particular, \(\ker(\lambda I-B_w)=\Delta_\lambda\ker(I-B_w)\).
Applying the preceding estimate to \(\Delta_\lambda^{-1}x\)
therefore gives
\[
    \operatorname{dist}(x,\ker(\lambda I-B_w))
    \leq C\|(\lambda I-B_w)x\|
    \qquad(x\in X,\ \lambda\in\mathbb T).
\]
Lemma~\ref{lem:periodic-roots} yields \textup{(i)}.
\end{proof}

Hevessy and Raunig~\cite[Question~4.13]{HR} asked whether
periodic shadowing for a given bilateral weighted shift on
\(c_0(\mathbb Z)\) is equivalent to periodic shadowing on
\(\ell^p(\mathbb Z)\). For invertible shifts, the preceding
corollary reduces this question to the Fredholm theory of
\(I-B_w\).

\begin{corollary}\label{cor:independent}
Let \(w=(w_j)_{j\in\mathbb Z}\) be a sequence of complex
scalars satisfying
\[
    0<\inf_{j\in\mathbb Z}|w_j|
    \leq\sup_{j\in\mathbb Z}|w_j|<\infty.
\]
If \(B_w\) has periodic shadowing on one of the spaces
\[
    c_0(\mathbb Z),\qquad \ell^p(\mathbb Z)
    \quad(1\leq p<\infty),
\]
then it has periodic shadowing on all of them.
\end{corollary}

\begin{proof}
The assumptions on \(w\) ensure that \(B_w\) is invertible on
each of these spaces. We claim that, on any such space \(X\),
the operator \(I-B_w\) has closed range if and only if it is
Fredholm.

Let \(x\in\ker(I-B_w)\) and let \(f\in X^*\) annihilate
\(\operatorname{ran}(I-B_w)\). Writing \(y_j=f(e_j)\), we have
\[
    x_j=w_{j+1}x_{j+1},
    \qquad y_{j+1}=w_{j+1}y_j
    \qquad(j\in\mathbb Z).
\]
Since the weights are nonzero, the two sequences are determined
by \(x_0\) and \(y_0\), respectively. Moreover, the values
\(f(e_j)\) determine \(f\) by density of the finitely supported
sequences. Thus both \(\ker(I-B_w)\) and the annihilator of
\(\operatorname{ran}(I-B_w)\) have dimension at most one.
If the range is closed, its annihilator identifies with the
dual of the quotient by the range. Hence the range has
codimension at most one, proving the claim.

The matrix of \(I-B_w\) has only two possibly nonzero diagonals,
both bounded. It therefore belongs to the Wiener algebra.
By Lindner's theorem~\cite[Theorem~1.2(a)]{Lindner}, with scalar
coefficients and \(E^0=c_0(\mathbb Z)\), Fredholmness on any one
of these spaces implies Fredholmness on all of them. The claim
and Corollary~\ref{cor:shiftrange} now give the conclusion.
\end{proof}

\section{Robustness of bounded and periodic shadowing}
\label{sec:perturbations}

By Corollary~\ref{cor:shiftrange}, an invertible bilateral
weighted shift on \(c_0(\mathbb Z)\) or \(\ell^p(\mathbb Z)\),
\(1\leq p<\infty\), has periodic shadowing precisely when it
has the shadowing property or is uniformly expansive.
For general automorphisms, the same two properties determine
which operators retain periodic shadowing under all sufficiently
small perturbations.

Let \(X\) be a complex Banach space. Denote by \(\mathcal B\),
\(\mathcal P\) and \(\mathcal U\) the classes of automorphisms
of \(X\) with bounded shadowing, the shadowing property and
uniform expansivity, respectively. By
Theorem~\ref{thm:bounded-periodic-shadowing}, \(\mathcal B\)
is also the class of automorphisms with periodic shadowing.

For a single operator, Schmoeger~\cite[Theorem~2(a)]{Schmoeger}
showed that the interior of the set of semi-regular operators
consists of the surjective operators and those bounded below.
Here the same alternative must hold throughout the unit circle.
We give a direct proof that also identifies a rank-one
perturbation at each point of \(\mathcal B\) outside its interior.
\begin{proposition}\label{prop:interior}
In the operator norm topology,
\[
    \operatorname{int}_{\operatorname{GL}(X)}\mathcal B
    =\mathcal P\cup\mathcal U.
\]
Moreover, for each \(T\in\mathcal B\setminus(\mathcal P\cup\mathcal U)\)
there exists a rank-one operator \(F\) such that \(T+tF\) is
invertible and fails to have bounded shadowing for every
sufficiently small \(t\in\mathbb C\setminus\{0\}\).
\end{proposition}

\begin{proof}
Given \(T\in\operatorname{GL}(X)\), write
\(S_\lambda=\lambda I-T\). By the spectral characterizations
of shadowing~\cite[Theorem~2.2]{DP} and uniform
expansivity~\cite[Theorem~1]{Hedlund}, we have
\[
\begin{aligned}
    T\in\mathcal P
    &\iff S_\lambda\text{ is surjective for every }\lambda\in\mathbb T,\\
    T\in\mathcal U
    &\iff S_\lambda\text{ is bounded below for every }\lambda\in\mathbb T.
\end{aligned}
\]
Since surjectivity and boundedness below are open conditions,
compactness of \(\mathbb T\) shows that \(\mathcal P\) and
\(\mathcal U\) are open. Moreover, either condition implies
semi-regularity. Thus Theorem~\ref{thm:bounded-periodic-shadowing} gives
\[
    \mathcal P\cup\mathcal U
    \subseteq\operatorname{int}_{\operatorname{GL}(X)}\mathcal B.
\]

For the reverse inclusion, fix
\(T\in\mathcal B\setminus(\mathcal P\cup\mathcal U)\).
The two spectral conditions above may a priori fail at different
points of the circle. We shall see that bounded shadowing forces
both to fail at every point.

By Lemma~\ref{lem:periodic-roots}, there exists a constant
\(C>0\) such that
\[
    \operatorname{dist}(x,\ker S_\lambda)\leq C\|S_\lambda x\|
    \qquad(x\in X,\ \lambda\in\mathbb T).
\]
If \(S_\lambda\) is injective, then
\(\|x\|\leq C\|S_\lambda x\|\) for every \(x\in X\).
If \(S_\lambda\) is surjective, then, for every \(f\in X^*\)
and \(x\in X\),
\[
    |f(S_\lambda x)|
    \leq\|S_\lambda^*f\|\operatorname{dist}(x,\ker S_\lambda)
    \leq C\|S_\lambda^*f\|\|S_\lambda x\|.
\]
Taking the supremum over all \(x\) with \(\|S_\lambda x\|\leq1\)
gives \(\|f\|\leq C\|S_\lambda^*f\|\).

Recall that the minimum modulus \(m(B)=\inf_{\|x\|=1}\|Bx\|\)
is continuous in the operator norm and that \(B\) is surjective
if and only if \(m(B^*)>0\). The preceding estimates show that
\[
    m(S_\lambda),\ m(S_\lambda^*)\in\{0\}\cup[C^{-1},\infty)
    \qquad(\lambda\in\mathbb T).
\]
Since \(T\notin\mathcal P\cup\mathcal U\), each of these
continuous functions vanishes somewhere on \(\mathbb T\).
By connectedness, both vanish identically.

In particular, \(S=I-T\) is neither bounded below nor
surjective. By Theorem~\ref{thm:bounded-periodic-shadowing},
\(S\) is semi-regular. Since its range is closed, injectivity
would imply boundedness below. We conclude that
\begin{equation}\label{eq:interior-obstruction}
    \{0\}\ne\ker S\subseteq\operatorname{ran}S\ne X.
\end{equation}

Fix \(0\ne e\in\ker S\). We seek a rank-one perturbation \(T_t\) of \(T\) for which \(e\)
remains a fixed point but no longer belongs to
\(\operatorname{ran}(I-T_t)\). To this end, choose
\(y\notin\operatorname{ran}S\) and, by Hahn--Banach, a functional
\(h\in X^*\) with \(h(e)=1\). Put
\[
    Fx=h(Sx)y\qquad(x\in X),\qquad T_t=T+tF.
\]
Since \(e\in\operatorname{ran}S\) and \(h(e)=1\), the range of
\(F\) is precisely the line spanned by \(y\). Moreover, \(Se=0\)
gives \(T_t e=e\) for every scalar \(t\). Suppose that \(t\ne0\)
and that \((I-T_t)x=e\) for some \(x\in X\). Then
\[
    Sx-e=t\,h(Sx)y.
\]
Since \(Sx-e\in\operatorname{ran}S\) and \(y\notin\operatorname{ran}S\),
we must have \(h(Sx)=0\). Hence \(Sx=e\), contradicting \(h(e)=1\).
Consequently,
\[
    e\in\ker(I-T_t)\setminus\operatorname{ran}(I-T_t)
    \qquad(t\ne0).
\]
For all sufficiently small \(t\ne0\), the operator \(T_t\) is
invertible and \(I-T_t\) fails to be semi-regular. It follows from
Theorem~\ref{thm:bounded-periodic-shadowing} that
\(T_t\notin\mathcal B\). Since \(T_t\to T\) as \(t\to0\),
this proves the reverse inclusion.
\end{proof}

We conclude with an example showing that \(\mathcal B\) need
not be open, even on a separable Hilbert space.

\begin{example}\label{ex:boundary}
Let \(H=\ell^2(\mathbb Z)\) and let \(R\) be the bilateral
weighted backward shift on \(H\) with weights
\[
    w_j=
    \begin{cases}
        2, & j>0,\\
        1/2, & j\leq0.
    \end{cases}
\]
The closed subspaces generated by \(\{e_j:j\leq0\}\) and
\(\{e_j:j>0\}\) are invariant under \(R\) and \(R^{-1}\),
respectively, and the corresponding restrictions have norm
\(1/2\). Thus \(R\) is generalized hyperbolic and has the
shadowing property~\cite[Remark~5.1]{MNST}. By the duality
between shadowing and uniform expansivity~\cite{DP}, its
Hilbert space adjoint \(R^*\) is uniformly expansive.

Consider the automorphism \(T=R\oplus R^*\) on \(X=H\oplus H\).
For every \(j,n\in\mathbb Z\),
\[
    R^ne_j=2^{|j|-|j-n|}e_{j-n}.
\]
Hence \(E^c(R)\) contains every finitely supported sequence,
while uniform expansivity gives \(E^c(R^*)=\{0\}\). It follows
that
\[
    M=\overline{E^c(T)}=H\oplus\{0\}.
\]
The restriction of \(T\) to \(M\) and the operator induced on
\(X/M\) identify with \(R\) and \(R^*\), respectively.
Corollary~\ref{cor:parts} therefore gives \(T\in\mathcal B\).

On the other hand, \(h=(2^{-|j|})_{j\in\mathbb Z}\) satisfies
\(Rh=h\). Thus \(T\) has a nonzero fixed point and
\(\operatorname{ran}(I-R^*)\subseteq h^\perp\). In particular,
\(I-T\) is neither injective nor surjective. By
Proposition~\ref{prop:interior},
\[
    T\in\mathcal B\setminus
    \operatorname{int}_{\operatorname{GL}(X)}\mathcal B.
\]
\end{example}

\bibliographystyle{plainnat}
\bibliography{md_references}

\end{document}